\documentclass[11pt,letterpaper,reqno]{amsart}
\usepackage[T1]{fontenc}
\usepackage{lmodern}
\usepackage{amsmath,amssymb,mathtools}
\usepackage[textwidth=6in,textheight=9in,centering]{geometry}
\usepackage{microtype}
\usepackage{enumitem}
\usepackage[colorlinks=true,citecolor=blue,linkcolor=black,urlcolor=black]{hyperref}
\hypersetup{
  pdftitle={Prescribed heteroclinic connections for singular Lagrangian systems via annular barriers growing in time},
  pdfauthor={Jiabin Zuo, Haozhe Chen, Mohamed Antabli}
}

\newtheorem{theo}{Theorem}[section]
\newtheorem{lemm}[theo]{Lemma}
\newtheorem{prop}[theo]{Proposition}
\newtheorem{coro}[theo]{Corollary}
\theoremstyle{definition}
\newtheorem{exam}[theo]{Example}
\newtheorem{rema}[theo]{Remark}

\newcommand{\R}{\mathbb{R}}
\newcommand{\Z}{\mathbb{Z}}
\newcommand{\M}{\mathcal{M}}
\newcommand{\AC}{\mathrm{AC}}
\newcommand{\qt}{\tilde q}
\newcommand{\qtdot}{\dot{\tilde q}}
\DeclareMathOperator{\dist}{dist}
\DeclareMathOperator{\conv}{conv}

\title[Prescribed heteroclinic connections]{Prescribed heteroclinic connections for singular Lagrangian systems via annular barriers growing in time}

\author{Jiabin Zuo}
\address{School of Mathematics and Information Science, Guangzhou University,
  230 Wai Huan Xi Road, Guangzhou Higher Education Mega Center,
  Guangzhou 510006, China}
\email{zuojiabin88@gzhu.edu.cn}
\thanks{Jiabin Zuo is the corresponding author.}

\author{Haozhe Chen}
\address{School of Mathematics and Information Science, Guangzhou University,
  230 Wai Huan Xi Road, Guangzhou Higher Education Mega Center,
  Guangzhou 510006, China}
\email{2112615047@e.gzhu.edu.cn}

\author{Mohamed Antabli}
\address{University of Tunis El Manar, Faculty of Sciences of Tunis,
  Department of Mathematics, EDP Laboratory (LR03ES04),
  El Manar 2092 Tunis, Tunisia}
\email{antablimohamed6@gmail.com}

\date{}
\thanks{The work of Jiabin Zuo is supported in part by the Guangdong Basic and
  Applied Basic Research Foundation (No.~2026A1515012273).}
\makeatletter
\@namedef{subjclassname@2020}{\textup{2020} Mathematics Subject Classification}
\makeatother
\subjclass[2020]{34C37, 37C29}
\keywords{Lagrangian systems, Hamiltonian systems, heteroclinic orbits, minimization methods}

\begin{document}

\begin{abstract}
We establish the existence of prescribed non-collision heteroclinic connections for singular Lagrangian systems with general convex kinetic energy. The kinetic energy $\Phi$ is an even, strictly convex, superlinear $G$-function; both $\Phi$ and its Fenchel conjugate $\Phi^*$ are globally $\Delta_2$-regular. The potential is $V(t,x)=V_0(t,x)-t^2\Psi(x)$, where $V_0$ is periodic in time, tends to $-\infty$ at a singularity $e$, and has a fixed discrete set $\M$ of global maximizers at every time, while $\Psi$ vanishes near $\M$ and equals one on annular barriers around its points. Under an Orlicz-type strong-force condition at $e$, adapted to $\Phi$, every ordered pair of distinct $a,b\in\M$ is joined by a non-collision solution of
\[
 \frac{d}{dt}\nabla\Phi(\dot q)+\nabla_xV(t,q)=0
\]
with $q(-\infty)=a$, $q(+\infty)=b$, and $\dot q(\pm\infty)=0$. By direct minimization, on a common action sublevel the barriers confine all crossings of the endpoint annuli to a bounded time interval, so both prescribed endpoints are preserved in the locally uniform limit of a minimizing sequence. No condition at spatial infinity is required. The solution is $C^1$ with $C^1$ momentum, hence $C^2$ when $\Phi^*\in C^2$. An example satisfying all assumptions shows that the Euclidean condition at spatial infinity and its Orlicz analogue may both fail.
\end{abstract}

\maketitle

\section{Introduction}\label{sec:intro}

A heteroclinic solution of a Lagrangian system joins two equilibria in the limits $t\to\pm\infty$. When both limiting equilibria are prescribed, the action must retain the labels of the endpoints under the concentration-compactness arguments used to find a critical point. For a time-periodic potential, finitely many translates of a path leave the action and the set of admissible endpoints unchanged. A minimizing sequence may thus develop a transition at temporal infinity, and a locally uniform limit need not satisfy both endpoint conditions. The present paper resolves this loss of compactness for a singular problem by adding a barrier whose cost grows with time.

We study
\begin{equation}\label{eq:system}
 \frac{d}{dt}\nabla\Phi(\dot q(t))+\nabla_xV(t,q(t))=0,
 \qquad t\in\R,
\end{equation}
where $\Phi$ is the kinetic energy and $V$ is defined on $\R\times(\R^N\setminus\{e\})$. A \emph{non-collision heteroclinic solution from $a$ to $b$} is a solution $q$ of \eqref{eq:system} such that
\[
 q(t)\ne e\quad(t\in\R),\qquad
 \lim_{t\to-\infty}q(t)=a,\qquad
 \lim_{t\to+\infty}q(t)=b,
\]
where $a\ne b$. For $\Phi(v)=|v|^2/2$, equation \eqref{eq:system} is $\ddot q+\nabla_xV(t,q)=0$. The Euclidean norm and inner product on $\R^N$ are denoted by $|\cdot|$ and $(\cdot,\cdot)$; the same symbol $(\cdot,\cdot)$ is used for the pairing on $\R$.

The kinetic energy $\Phi\in C^1(\R^N,[0,\infty))$ is assumed to satisfy
\begin{enumerate}[label=(G\arabic*),itemsep=1pt,topsep=3pt,parsep=0pt]
\item $\Phi(0)=0$;
\item $\displaystyle\lim_{|x|\to\infty}\frac{\Phi(x)}{|x|}=+\infty$;
\item $\Phi$ is strictly convex;
\item $\Phi(-x)=\Phi(x)$ for every $x\in\R^N$.
\end{enumerate}
Condition (G2) is the superlinear growth condition. The Fenchel conjugate of $\Phi$ is
\[
 \Phi^*(y)=\sup_{x\in\R^N}\{(x,y)-\Phi(x)\},\qquad y\in\R^N.
\]
We assume that there is $L>0$ such that
\begin{equation}\label{eq:delta2}
 \Phi(2x)\le L\Phi(x),\qquad
 \Phi^*(2y)\le L\Phi^*(y)
 \qquad(x,y\in\R^N).
\end{equation}
Following the construction in \cite[Section~1]{izy2020}, put
\[
 \gamma(r)=\min_{|x|=r}\Phi(x)\quad(r\ge0),
\]
and extend $\gamma$ evenly to $\R$. Let $\phi=\conv\gamma$ be the greatest convex function on $\R$ bounded above by $\gamma$, and let
\[
 \phi^*(s)=\sup_{r\in\R}\{(r,s)-\phi(r)\},\qquad s\in\R,
\]
be its Fenchel conjugate. For $\xi\in\R^N$ and $r>0$, write $B_r(\xi)=\{x\in\R^N:|x-\xi|<r\}$. For a nonempty set $A\subset\R^N$, set $\dist(\xi,A)=\inf_{x\in A}|\xi-x|$.

Let $V_0\in C^1(\R\times(\R^N\setminus\{e\}),\R)$. We impose the following conditions:
\begin{enumerate}[itemsep=1pt,topsep=3pt,parsep=0pt]
\item[(V1)] $V_0(t,x)\to-\infty$ as $x\to e$, uniformly with respect to $t\in\R$;
\item[(V2)] there is $\tau>0$ such that $V_0(t+\tau,x)=V_0(t,x)$ for all $(t,x)\in\R\times(\R^N\setminus\{e\})$;
\item[(V3)] for every $t\in\R$, the function $V_0(t,\cdot)$ attains its global maximum $0$ on $\R^N\setminus\{e\}$, and
 \[
  \{x\in\R^N\setminus\{e\}:V_0(t,x)=0\}=\M,
 \]
 where $\M$ is a discrete subset of $\R^N\setminus\{e\}$ with at least two elements;
\item[(V4)] there are a neighborhood $\Omega_e$ of $e$ and $U\in C^1(\Omega_e\setminus\{e\},\R)$ such that
 \[
  |U(x)|\to+\infty\quad(x\to e),\qquad
  \phi^*(|\nabla U(x)|)\le -V_0(t,x)
 \]
 for every $x\in\Omega_e\setminus\{e\}$ and every $t\in\R$;
\item[(V5)] $V(t,x)=V_0(t,x)-t^2\Psi(x)$, where $\Psi\in C^\infty(\R^N,[0,1])$, and for every $\xi\in\M$ there is
 \[
  0<\rho_\xi<\min\left\{1,\frac1{10}
   \dist\bigl(\xi,\{e\}\cup(\M\setminus\{\xi\})\bigr)\right\}
 \]
 such that
 \[
  \Psi=0\quad\text{on }B_{\rho_\xi}(\xi),\qquad
  \Psi=1\quad\text{whenever }2\rho_\xi\le|x-\xi|\le3\rho_\xi.
 \]
\end{enumerate}
Condition (V4) is the strong-force condition at $e$; the sets $\{2\rho_\xi\le|x-\xi|\le3\rho_\xi\}$, $\xi\in\M$, are the annular barriers. Since $V_0\le0$ and $0\le\Psi\le1$, we have $V\le V_0\le0$. Moreover,
\begin{equation}\label{eq:zero-set}
 V(t,x)=0\quad\Longleftrightarrow\quad x\in\M.
\end{equation}
Indeed, $V(t,x)=0$ and $V_0(t,x)\le0$, $t^2\Psi(x)\ge0$ force $V_0(t,x)=0$ and $t^2\Psi(x)=0$; the first equality gives $x\in\M$, while conversely $x\in\M$ gives $V_0(t,x)=0$ and $\Psi(x)=0$. For $x=e$ we set $-V(t,e)=+\infty$.

\begin{theo}\label{thm:main}
Let $N\ge2$. Assume that $\Phi$ satisfies \textup{(G1)--(G4)} and \eqref{eq:delta2}, that $V_0$ satisfies \textup{(V1)--(V4)}, and that $V$ is given by \textup{(V5)}. Then, for every ordered pair of distinct points $a,b\in\M$, the problem
\begin{equation}\label{eq:endpoints}
\begin{cases}
 \displaystyle\frac{d}{dt}\nabla\Phi(\dot q(t))
   +\nabla_xV(t,q(t))=0, & t\in\R,\\[.4em]
 q(-\infty)=a,\quad q(+\infty)=b,\quad \dot q(\pm\infty)=0
\end{cases}
\end{equation}
has a non-collision solution $q\in C^1(\R,\R^N\setminus\{e\})$ with $\nabla\Phi(\dot q)\in C^1(\R,\R^N)$; equation \eqref{eq:system} holds for every $t\in\R$. If in addition $\Phi^*\in C^2(\R^N)$, then $q\in C^2(\R,\R^N\setminus\{e\})$.
\end{theo}

Condition (V4) is the form taken by Gordon's condition \cite[pp.~113--114]{gordon} for a general kinetic energy. For quadratic $\Phi$, it reduces to the Euclidean inequality. Put
\[
 \Phi(v)=\frac12|v|^2,\qquad \phi(r)=\frac12r^2,\qquad \phi^*(s)=\frac12s^2.
\]
With $W=U/\sqrt2$, the inequality in (V4) becomes $|\nabla W|^2\le -V_0$.

On an annular barrier, \eqref{eq:zero-set} and (V5) give $-V(t,x)\ge t^2$. A path of action at most $C$ can reach the middle sphere $|x-\xi|=5\rho_\xi/2$ at time $t$ only after spending positive time in this barrier. The precise estimate is
\begin{equation}\label{eq:barrier-intro}
 C\ge\int_{t-h}^{t+h}s^2\,ds=2ht^2+\frac23h^3,
\end{equation}
where $h>0$ depends only on $C,a,b$; see Lemma~\ref{lem:bounds}. Thus a crossing time satisfies $|t|\le T(C,a,b)$, and a minimizing sequence cannot move either transition to temporal infinity.

The proof uses only the divergence of the local time integral of the barrier weight. If $c\in L^1_{\mathrm{loc}}(\R)$ is nonnegative and
\[
 \int_{t-h}^{t+h}c(s)\,ds\longrightarrow+\infty
 \qquad(|t|\to+\infty)
\]
for every fixed $h>0$, then $c$ can replace $t^2$ in (V5). The divergence of $\int_\R c$ alone does not give this confinement, since it does not prevent a single crossing from being placed where $c$ is small.

The result is related to several lines of work. For autonomous Hamiltonians periodic in the spatial variables, with isolated global maximizers, Rabinowitz \cite[Theorem~3.30]{rabinowitz1989} proved that every maximizer is the endpoint of at least two heteroclinic orbits, one issuing from it and one terminating at it. Izydorek and Janczewska \cite{izy2007} removed autonomy and spatial periodicity under uniform positivity of $-V$ away from $\M$, growth of $-V$ at temporal infinity, and a smallness condition on the potential integral along $\M$; their result prescribes one initial endpoint. Huang and Tang \cite[Theorems~1.1 and~1.2]{huang2013} obtained connections between two prescribed endpoints under two-sided quadratic bounds near $\M$, a global Lipschitz bound on the gradient of the potential, and an action-gap inequality.

In the singular setting, Antabli and Boughariou \cite[Theorem~1]{antabli2024} combined a Euclidean strong-force condition near $e$ with an auxiliary function $U_\infty$ satisfying $|U_\infty(x)|\to+\infty$ and $|\nabla U_\infty(x)|^2\le -V(t,x)$ at spatial infinity, and proved that each $a_0\in\M$ admits a non-collision orbit into $\M\setminus\{a_0\}$. The planar weak-force case was treated in \cite{antabli2025}; homoclinic orbits at spatial infinity were studied earlier in \cite{serra1994homoclinic}. For general $G$-functions, Izydorek, Janczewska and Mawhin \cite{izy2020} and Izydorek, Janczewska and Waterstraat \cite{izy2021} introduced the Orlicz form of the strong-force condition and constructed homoclinics at a unique maximizer; a uniform negativity condition at spatial infinity is still imposed there. Zuo, Liu and Antabli \cite{zuo} prescribed both endpoints for a nonsingular potential by requiring $-V(t,x)\to+\infty$ as $|t|\to+\infty$, which rules out periodicity. The annular barrier in (V5), whose strength grows quadratically in time, is inactive near $\M$ and leaves the periodic background intact. No condition at spatial infinity is required; Example~\ref{ex:barrier} shows that both the Euclidean condition at infinity and its Orlicz analogue may fail.

We use (V4) through the Fenchel--Young inequality in the form
\begin{equation}\label{eq:strong-force-chain}
 \bigl|(\nabla U(q),\dot q)\bigr|
 \le\phi(|\dot q|)+\phi^*(|\nabla U(q)|)
 \le\Phi(\dot q)-V_0(t,q),\qquad q\in\Omega_e\setminus\{e\}.
\end{equation}
Here the second inequality uses $\phi(|\dot q|)\le\Phi(\dot q)$ and (V4). Since $-V\ge -V_0$, the last expression is at most $\Phi(\dot q)-V(t,q)$. Inequality \eqref{eq:strong-force-chain} bounds the oscillation of $U$ along a path segment in $\Omega_e\setminus\{e\}$ by its action, and hence excludes finite-time collision with $e$; see Lemma~\ref{lem:noncollision}. This is the only place where the strong-force condition is used.

\begin{coro}\label{cor:reverse}
Under the hypotheses of Theorem~\ref{thm:main}, assume in addition that $V_0(-t,x)=V_0(t,x)$ for all $(t,x)$. If $q$ solves \eqref{eq:endpoints} for the ordered pair $(a,b)$, then $t\mapsto q(-t)$ solves \eqref{eq:endpoints} for $(b,a)$.
\end{coro}

\begin{rema}
For $\Phi(v)=|v|^p/p$, $1<p<\infty$, equation \eqref{eq:system} is the $p$-Laplacian system
\[
 \frac{d}{dt}\bigl(|\dot q(t)|^{p-2}\dot q(t)\bigr)+\nabla_xV(t,q(t))=0.
\]
Here $\Phi^*(y)=|y|^{p'}/p'$, where $p'=p/(p-1)$, and $\Phi^*\in C^2(\R^N)$ exactly when $1<p\le2$. For an invertible matrix $A$, the kinetic energy $|Av|^p/p$ has conjugate $|A^{-\mathsf T}y|^{p'}/p'$ and the same $C^2$ criterion. If $A^{\mathsf T}A$ is not a scalar multiple of the identity, this kinetic energy depends on the direction of $v$.
\end{rema}

Section~\ref{sec:preliminaries} gives the convex and Orlicz preliminaries. Section~\ref{sec:existence} constructs a minimizer with the prescribed endpoints, Section~\ref{sec:regularity} proves non-collision and regularity, and Section~\ref{sec:example} gives the sharp example. The proofs of Theorem~\ref{thm:main} and Corollary~\ref{cor:reverse} are completed in Section~\ref{sec:regularity}.

\section{Preliminaries}\label{sec:preliminaries}

Throughout this section, $\Phi$ satisfies \textup{(G1)--(G4)} and \eqref{eq:delta2}. We first record the convex estimates, then introduce the Orlicz path space and its compactness properties.

\subsection*{Convex duality and the supporting function}

Since $\Phi\ge0$, $\Phi(0)=0$ and $\Phi$ is strictly convex, we have $\Phi(x)>0$ for $x\ne0$. By \cite[Chapter~E, Corollary~4.1.3]{hiriart}, $\Phi^*\in C^1(\R^N)$ is strictly convex. It is nonnegative, even and satisfies $\Phi^*(0)=0$. To see its superlinearity, fix $R>0$. For $y\ne0$, taking $x=Ry/|y|$ in the definition of $\Phi^*$ gives
\[
 \Phi^*(y)\ge R|y|-\max_{|x|=R}\Phi(x).
\]
Since $R$ is arbitrary, $\Phi^*(y)/|y|\to+\infty$ as $|y|\to\infty$.

The definition of $\Phi^*$ yields the Fenchel--Young inequality
\begin{equation}\label{eq:fy}
 (x,y)\le\Phi(x)+\Phi^*(y),\qquad x,y\in\R^N.
\end{equation}
Equality holds if and only if $y=\nabla\Phi(x)$, or equivalently $x=\nabla\Phi^*(y)$ \cite[Chapter~E, Corollary~1.4.4]{hiriart}. Thus $\nabla\Phi$ and $\nabla\Phi^*$ are continuous inverse maps. With $y=\nabla\Phi(x)$, equality in \eqref{eq:fy} gives
\begin{equation}\label{eq:fenchel-identity}
 \Phi^*(\nabla\Phi(x))=(x,\nabla\Phi(x))-\Phi(x).
\end{equation}
By convexity and differentiability, $\Phi(2x)\ge\Phi(x)+(x,\nabla\Phi(x))$. Combining this with \eqref{eq:fenchel-identity} and \eqref{eq:delta2} yields
\begin{equation}\label{eq:fenchel-bound}
 0\le\Phi^*(\nabla\Phi(x))
 =(x,\nabla\Phi(x))-\Phi(x)
 \le\Phi(2x)-2\Phi(x)
 \le L\Phi(x),\qquad x\in\R^N.
\end{equation}
The same estimate is used, in a scalar form, in \cite[Section~1]{izy2021}.

\begin{lemm}\label{lem:support}
The convex envelope $\phi$ is finite-valued, continuous, even and convex. It satisfies
\begin{equation}\label{eq:supporting}
 \phi(0)=0,\qquad 0\le\phi(|x|)\le\gamma(|x|)\le\Phi(x)
 \qquad(x\in\R^N).
\end{equation}
Moreover, $\phi$ is strictly increasing on $[0,\infty)$,
\[
 \lim_{r\to+\infty}\frac{\phi(r)}r=+\infty,
 \qquad \phi([0,\infty))=[0,\infty).
\]
\end{lemm}

\begin{proof}
For each $r\in\R$, the minimum defining $\gamma(r)$ is attained on the compact sphere $\{|x|=|r|\}$, and $\gamma$ is continuous and even. The zero function is convex and bounded above by $\gamma$, so maximality of $\phi$ gives $0\le\phi\le\gamma$. Hence $\phi(0)\le\gamma(0)=0$, while nonnegativity gives $\phi(0)\ge0$; consequently $\phi(0)=0$ and \eqref{eq:supporting} holds. The function $r\mapsto\phi(-r)$ is convex and is bounded above by $\gamma$, because $\phi\le\gamma$ and $\gamma$ is even. Maximality gives $\phi(-r)\le\phi(r)$, and substituting $-r$ for $r$ gives the reverse inequality, so $\phi$ is even. A finite convex function on $\R$ is continuous.

Let $A,R>0$ and suppose that $\gamma(s)\ge A|s|$ for $|s|\ge R$. The even convex function $s\mapsto A(|s|-R)_+$ lies below $\gamma$: it is zero on $|s|\le R$, and the bound holds on $|s|\ge R$ by assumption. Therefore
\begin{equation}\label{eq:support-lower}
 \phi(s)\ge A(|s|-R)_+,\qquad s\in\R.
\end{equation}
To prove positivity at a fixed $r>0$, choose $R=r/2$. On the compact annulus $R\le|x|\le S$, the continuous positive function $\Phi(x)/|x|$ has a positive minimum; for sufficiently large $S$, condition (G2) makes this ratio at least one outside the annulus. Thus some $A>0$ satisfies $\gamma(s)\ge A|s|$ for $|s|\ge R$, and \eqref{eq:support-lower} yields $\phi(r)\ge Ar/2>0$.

Now fix $A>0$. By (G2), there is $R>0$ with $\gamma(s)\ge A|s|$ for $|s|\ge R$, and \eqref{eq:support-lower} gives
\[
 \liminf_{r\to+\infty}\frac{\phi(r)}r\ge A.
\]
Since $A$ is arbitrary, $\phi(r)/r\to+\infty$.

For $0\le s<r$, convexity and $\phi(0)=0$ give $\phi(s)\le(s/r)\phi(r)<\phi(r)$, because $\phi(r)>0$. Hence $\phi$ is strictly increasing on $[0,\infty)$. Continuity, $\phi(0)=0$ and $\phi(r)\to+\infty$ now show that $\phi([0,\infty))=[0,\infty)$.
\end{proof}

For every fixed $s\in\R$, the superlinearity of $\phi$ gives $(r,s)-\phi(r)\to-\infty$ as $|r|\to\infty$; continuity of $\phi$ therefore makes $\phi^*(s)$ finite. The definition yields
\[
 (r,s)\le\phi(r)+\phi^*(s),\qquad r,s\in\R.
\]
We denote by $\phi^{-1}$ the inverse of the restriction $\phi:[0,\infty)\to[0,\infty)$.

\subsection*{Orlicz spaces and the path space}

Let $\Omega\subset\R$ be an interval. Following \cite[Section~2]{trudinger} and \cite[Definition~2.2]{le}, define the Orlicz space $L_\Phi(\Omega)$ and its Luxemburg norm by
\[
\begin{gathered}
 L_\Phi(\Omega)=
 \left\{u:\Omega\to\R^N\text{ measurable}:
 \int_\Omega\Phi\left(\frac{u(t)}{\lambda}\right)dt<\infty
 \text{ for some }\lambda>0\right\},\\
 \|u\|_{L_\Phi(\Omega)}
 =\inf\left\{\lambda>0:
 \int_\Omega\Phi\left(\frac{u(t)}{\lambda}\right)dt\le1\right\}.
\end{gathered}
\]
Under the two global $\Delta_2$ bounds \eqref{eq:delta2}, we may replace the condition in this definition by $\int_\Omega\Phi(u(t))\,dt<\infty$. Indeed, the inclusion $\int_\Omega\Phi(u)<\infty\Rightarrow u\in L_\Phi(\Omega)$ is obtained with $\lambda=1$. Conversely, let $u\in L_\Phi(\Omega)$ and choose $\lambda>0$ with $\int_\Omega\Phi(u/\lambda)<\infty$. Let $m\ge0$ be an integer with $2^m\ge\lambda$. Since $\Phi$ is convex, $\Phi(0)=0$ and $\Phi\ge0$, the map $r\mapsto\Phi(rx)$ is nondecreasing on $[1,\infty)$ for every $x\in\R^N$. Iterating \eqref{eq:delta2} and using $2^m/\lambda\ge1$ gives
\[
 \Phi(u(t))\le\Phi\!\left(\frac{2^mu(t)}{\lambda}\right)
 \le L^m\Phi\!\left(\frac{u(t)}{\lambda}\right),
 \qquad\text{a.e. }t\in\Omega.
\]
Hence $\Phi(u)$ is integrable. We use this equivalent modular description throughout. Under \eqref{eq:delta2}, $L_\Phi(\Omega)$ is a reflexive Banach space \cite{ruf}.

By (G2), there is $B>0$ such that
\[
 |x|\le\Phi(x)+B,\qquad x\in\R^N.
\]
Let $u\in L_\Phi(\Omega)$ and let $J\subset\Omega$ be a bounded subinterval of length $|J|$. For every $\lambda>\|u\|_{L_\Phi(\Omega)}$,
\[
 \int_J|u(t)|\,dt
 \le\lambda\int_\Omega\Phi\!\left(\frac{u(t)}{\lambda}\right)dt+B|J|\lambda
 \le(1+B|J|)\lambda.
\]
Letting $\lambda\downarrow\|u\|_{L_\Phi(\Omega)}$ gives
\begin{equation}\label{eq:local-l1}
 \|u\|_{L^1(J)}\le(1+B|J|)\|u\|_{L_\Phi(\Omega)}.
\end{equation}
In particular, convergence in $L_\Phi(\Omega)$ implies convergence in $L^1_{\mathrm{loc}}(\Omega,\R^N)$.

Let $\AC_{\mathrm{loc}}(\R,\R^N)$ be the space of locally absolutely continuous maps. Set
\[
 E=\{q\in\AC_{\mathrm{loc}}(\R,\R^N):\dot q\in L_\Phi(\R)\},
 \qquad \|q\|_E=|q(0)|+\|\dot q\|_{L_\Phi(\R)}.
\]
For $q\in E$, the fundamental theorem of calculus gives
\[
 q(t)=q(0)+\int_0^t\dot q(s)\,ds,\qquad t\in\R.
\]
Thus $q$ is determined by $(q(0),\dot q)$. Conversely, if $x\in\R^N$ and $v\in L_\Phi(\R)$, then $v\in L^1_{\mathrm{loc}}(\R,\R^N)$ and $q(t)=x+\int_0^t v(s)\,ds$ belongs to $E$, with $q(0)=x$ and $\dot q=v$ almost everywhere. Consequently,
\[
 q\longmapsto(q(0),\dot q):E\longrightarrow\R^N\times L_\Phi(\R)
\]
is an isometric isomorphism, and $E$ is a reflexive Banach space.

\begin{lemm}\label{lem:path-compactness}
Set $\omega(0)=0$ and $\omega(h)=h\phi^{-1}(1/h)$ for $h>0$. For every $q\in E$ and all $s,t\in\R$,
\begin{equation}\label{eq:luxemburg-modulus}
 |q(t)-q(s)|\le\|\dot q\|_{L_\Phi(\R)}\,\omega(|t-s|).
\end{equation}
For every compact interval $J\subset\R$, the restriction map $q\mapsto q|_J$ from $E$ to $C(J,\R^N)$ is compact. In particular,
\[
 q_n\rightharpoonup q\ \text{in }E
 \quad\Longrightarrow\quad
 \|(q_n-q)|_J\|_{C(J,\R^N)}\longrightarrow0.
\]
\end{lemm}

\begin{proof}
Fix $s<t$ and put $h=t-s$. Let $\lambda>\|\dot q\|_{L_\Phi(\R)}$. By absolute continuity, Jensen's inequality for the convex function $\phi$, monotonicity of $\phi$ on $[0,\infty)$ and \eqref{eq:supporting},
\[
 \phi\!\left(\frac{|q(t)-q(s)|}{\lambda h}\right)
 \le\frac1h\int_s^t\phi\!\left(\frac{|\dot q(r)|}{\lambda}\right)dr
 \le\frac1h\int_s^t\Phi\!\left(\frac{\dot q(r)}{\lambda}\right)dr
 \le\frac1h.
\]
Applying $\phi^{-1}$ and letting $\lambda\downarrow\|\dot q\|_{L_\Phi(\R)}$ gives \eqref{eq:luxemburg-modulus}. Put $r=\phi^{-1}(1/h)$. Then $\omega(h)=r/\phi(r)$; since $\phi$ grows superlinearly, $\omega(h)\to0$ as $h\downarrow0$. Continuity of $\phi^{-1}$ makes $\omega$ continuous on $[0,\infty)$.

Let $T>0$ and $J\subset[-T,T]$. Taking $s=0$ in \eqref{eq:luxemburg-modulus} gives
\[
 \sup_{t\in J}|q(t)|\le |q(0)|+C_T\|\dot q\|_{L_\Phi(\R)},
 \qquad C_T=\max_{0\le h\le T}\omega(h).
\]
Hence bounded subsets of $E$ are uniformly bounded and equicontinuous on $J$. The Arzel\`{a}--Ascoli theorem proves compactness of the restriction map. Since a compact linear operator maps weakly convergent sequences to norm-convergent sequences, $q_n\rightharpoonup q$ in $E$ implies $q_n|_J\to q|_J$ in $C(J,\R^N)$.
\end{proof}

\section{Existence of a minimizer with both endpoints}\label{sec:existence}

For a locally absolutely continuous path $q:\R\to\R^N$, let
\[
 I(q)=\int_\R\bigl[\Phi(\dot q(t))-V(t,q(t))\bigr]\,dt
\]
be its action, with values in $[0,\infty]$; the integrand is nonnegative by $\Phi\ge0$ and $V\le0$. For distinct $a,b\in\M$, define
\[
 \Gamma(a,b)=\{q\in E:q(-\infty)=a,\ q(+\infty)=b,\ I(q)<\infty\}.
\]
The set $\Gamma(a,b)$ is nonempty. Indeed, since $N\ge2$, the punctured space $\R^N\setminus\{e\}$ is path-connected. Choose a polygonal path from $a$ to $b$ in $\R^N\setminus\{e\}$, parametrized on $[0,1]$, and extend it by $a$ for $t<0$ and by $b$ for $t>1$. The integrand is bounded on $[0,1]$ and vanishes on the two tails by \eqref{eq:zero-set}; hence the extension has finite action. Therefore
\begin{equation}\label{eq:infimum}
 0\le c:=\inf_{q\in\Gamma(a,b)}I(q)<\infty.
\end{equation}

\begin{lemm}\label{lem:bounds}
Assume \textup{(G1)--(G4)}, \eqref{eq:delta2} and \textup{(V1)--(V3)}, \textup{(V5)}. For $C>0$, set
\[
 S_C(a,b)=\{q\in\Gamma(a,b):I(q)\le C\}.
\]
Then $S_C(a,b)$ is bounded in $E$ and in $L^\infty(\R,\R^N)$, and its elements are equicontinuous. Moreover, there is $T=T(C,a,b)>0$ such that every $q\in S_C(a,b)$ satisfies
\begin{equation}\label{eq:tails}
 |q(t)-a|<\frac52\rho_a\quad(t\le-T),\qquad
 |q(t)-b|<\frac52\rho_b\quad(t\ge T).
\end{equation}
\end{lemm}

\begin{proof}
Let $q\in S_C(a,b)$. Since $V\le0$,
\[
 \int_\R\Phi(\dot q(t))\,dt\le I(q)\le C.
\]
By convexity and $\Phi(0)=0$,
\[
 \int_\R\Phi\!\left(\frac{\dot q(t)}{1+C}\right)dt
 \le\frac1{1+C}\int_\R\Phi(\dot q(t))\,dt
 \le\frac{C}{1+C}\le1,
\]
so $\|\dot q\|_{L_\Phi(\R)}\le1+C$. Inequality \eqref{eq:luxemburg-modulus} now gives
\begin{equation}\label{eq:modulus}
 |q(s)-q(t)|\le(1+C)\omega(|s-t|),\qquad s,t\in\R,
\end{equation}
which proves equicontinuity because $\omega(h)\to0$ as $h\downarrow0$.

Choose $h>0$ such that
\[
 (1+C)\max_{0\le r\le h}\omega(r)
 <\frac12\min\{\rho_a,\rho_b\}.
\]
If $|q(t)-\xi|=5\rho_\xi/2$ for $\xi\in\{a,b\}$, then \eqref{eq:modulus} gives
\[
 2\rho_\xi<|q(s)-\xi|<3\rho_\xi,\qquad |s-t|\le h.
\]
Thus $q(s)$ lies on the annular barrier around $\xi$ for every $s\in[t-h,t+h]$. By (V5) and $V_0\le0$,
\[
 -V(s,q(s))=t^2\Psi(q(s))-V_0(s,q(s))\ge s^2.
\]
Consequently,
\[
 C\ge I(q)\ge\int_{t-h}^{t+h}-V(s,q(s))\,ds
 \ge\int_{t-h}^{t+h}s^2\,ds=2ht^2+\frac23h^3.
\]
Take $T>\sqrt{C/(2h)}$. Then neither of the spheres $|q(t)-\xi|=5\rho_\xi/2$, $\xi\in\{a,b\}$, is reached for $|t|\ge T$. On $(-\infty,-T]$, the continuous function $t\mapsto|q(t)-a|$ tends to $0$ as $t\to-\infty$ and does not take the value $5\rho_a/2$; hence it stays strictly below this value. The same argument applies to $t\mapsto|q(t)-b|$ on $[T,+\infty)$, which proves \eqref{eq:tails}.

For $t\in[-T,T]$, \eqref{eq:modulus} with $s=-T$ and \eqref{eq:tails} give
\[
 |q(t)|\le |a|+\frac52\rho_a
 +(1+C)\max_{0\le r\le2T}\omega(r)=:K.
\]
Together with \eqref{eq:tails}, this bounds $|q|$ on all of $\R$. Therefore $\|q\|_E\le K+1+C$, uniformly for $q\in S_C(a,b)$.
\end{proof}

\begin{lemm}\label{lem:limits}
Assume \textup{(G1)--(G4)}, \eqref{eq:delta2} and \textup{(V1)--(V3)}, \textup{(V5)}. If $q\in E\cap L^\infty(\R,\R^N)$ and $I(q)<\infty$, then the limits $q(\pm\infty)$ exist and belong to $\M$.
\end{lemm}

\begin{proof}
Let $|q(t)|\le K$ for all $t$. By \eqref{eq:luxemburg-modulus}, $q$ is uniformly continuous. Suppose that $\dist(q(t),\M)\not\to0$ as $t\to+\infty$. Then there are $\varepsilon\in(0,1)$ and a sequence $t_j\to+\infty$ such that
\[
 \dist(q(t_j),\M)\ge\varepsilon.
\]
Uniform continuity gives $h>0$ such that $|q(t)-q(t_j)|<\varepsilon/2$ for $|t-t_j|\le h$, and hence
\[
 \dist(q(t),\M)>\frac\varepsilon2,\qquad |t-t_j|\le h.
\]
Passing to a subsequence, we may assume that the intervals $[t_j-h,t_j+h]$ are pairwise disjoint.

By (V1), there is a neighborhood $\mathcal O$ of $e$ and $\delta_0>0$ with $-V_0\ge\delta_0$ on $(\mathcal O\setminus\{e\})\times\R$. On the compact set
\[
 \{x\in\R^N\setminus\mathcal O:|x|\le K,\ \dist(x,\M)\ge\varepsilon/2\}
\]
the continuous function $-V_0$ is strictly positive. Periodicity and compactness on one period therefore give a single $\delta_\varepsilon>0$ such that
\[
 -V(t,x)\ge\delta_\varepsilon
 \quad\text{whenever }|x|\le K,\ \dist(x,\M)\ge\varepsilon/2.
\]
At $x=e$ the extended function $-V$ takes the value $+\infty$. Since $-V\ge -V_0$, we obtain
\[
 I(q)\ge\sum_{j=1}^\infty\int_{t_j-h}^{t_j+h}-V(t,q(t))\,dt
 \ge\sum_{j=1}^\infty2h\delta_\varepsilon=+\infty,
\]
a contradiction. Thus $\dist(q(t),\M)\to0$ as $t\to+\infty$.

The set $\M$ is closed in $\R^N$: $V_0(t,\cdot)$ is continuous away from $e$ and tends to $-\infty$ as $x\to e$, so $\{V_0(t,\cdot)=0\}$ cannot accumulate at $e$, and it is closed outside $e$. By (V3), $\M$ is discrete. Therefore
\[
 F:=\M\cap\overline B_{K+1}(0)
\]
is finite. Eventually $\dist(q(t),\M)<1$. Every point of $\M\setminus F$ is at distance greater than one from $q(t)$, so for large $t$ a nearest point of $\M$ lies in $F$. Choose $0<\eta<1/3$ such that distinct points of $F$ are at least $3\eta$ apart. For sufficiently large $t$, $q(t)$ belongs to one of the disjoint balls $B_\eta(\xi)$, $\xi\in F$. Since $q$ is continuous and $\dist(q(t),\M)\to0$, the image of a tail of $q$ cannot pass from one such ball to another; it remains in a single ball. For that ball, its center is the unique nearest point of $\M$, and hence $q(t)\to\xi$ as $t\to+\infty$. The argument at $-\infty$ is the same.
\end{proof}

\begin{prop}\label{prop:minimizer}
Assume \textup{(G1)--(G4)}, \eqref{eq:delta2} and \textup{(V1)--(V3)}, \textup{(V5)}. Let $c$ be the infimum in \eqref{eq:infimum}. Then there exists $\qt\in\Gamma(a,b)$ such that $I(\qt)=c$.
\end{prop}

\begin{proof}
Choose a minimizing sequence $(q_n)\subset\Gamma(a,b)$ with $I(q_n)\le C$ for some $C>0$. By Lemma~\ref{lem:bounds}, $(q_n)$ is bounded in the reflexive space $E$. After passing to a subsequence,
\[
 q_n\rightharpoonup\qt\quad\text{in }E,
 \qquad \dot q_n\rightharpoonup\qtdot\quad\text{in }L_\Phi(\R).
\]
By Lemma~\ref{lem:path-compactness}, $q_n\to\qt$ locally uniformly; in particular $\qt$ is bounded, since the bounds of Lemma~\ref{lem:bounds} are uniform in $n$.

We show that $I$ is weakly sequentially lower semicontinuous on $E$. For the kinetic term, let $v_n\to v$ in $L_\Phi(\R)$. By \eqref{eq:local-l1}, $v_n\to v$ in $L^1_{\mathrm{loc}}$. Passing to a subsequence along which $\int_\R\Phi(v_n)$ tends to the lower limit and then to a further subsequence converging almost everywhere to $v$, Fatou's lemma gives
\[
 \int_\R\Phi(v)\,dt\le\liminf_{n\to\infty}\int_\R\Phi(v_n)\,dt.
\]
Thus $v\mapsto\int_\R\Phi(v)$ is lower semicontinuous in the $L_\Phi$ norm. It is convex, and its sublevel sets are norm closed; hence it is weakly lower semicontinuous.

The extended function $-V(t,\cdot)$ is nonnegative and lower semicontinuous, including at $e$ by (V1) and $-V\ge-V_0$. Since $q_n(t)\to\qt(t)$ for every $t$,
\[
 -V(t,\qt(t))\le\varliminf_{n\to\infty}\bigl[-V(t,q_n(t))\bigr].
\]
Fatou's lemma and the kinetic lower semicontinuity give
\[
 I(\qt)\le\varliminf_{n\to\infty}I(q_n)=c.
\]
By Lemma~\ref{lem:limits}, $\qt(\pm\infty)\in\M$. Passing to the pointwise limit in \eqref{eq:tails} and then taking the limits as $t\to\pm\infty$ yields
\[
 \qt(-\infty)\in\M\cap\overline B_{5\rho_a/2}(a)=\{a\},\qquad
 \qt(+\infty)\in\M\cap\overline B_{5\rho_b/2}(b)=\{b\}.
\]
The equalities follow from (V5): the ball $\overline B_{5\rho_a/2}(a)$ meets $\M$ only at $a$, and similarly for $b$. Thus $\qt\in\Gamma(a,b)$, and the definition of $c$ gives $I(\qt)=c$.
\end{proof}

\section{Non-collision, regularity and completion of the proof}\label{sec:regularity}

\begin{lemm}\label{lem:noncollision}
In addition to the hypotheses of Proposition~\ref{prop:minimizer}, assume \textup{(V4)}. If $\qt$ is the minimizer given by Proposition~\ref{prop:minimizer}, then $\qt(t)\ne e$ for every $t\in\R$.
\end{lemm}

\begin{proof}
Suppose that $\qt(t_0)=e$. Since $\qt(+\infty)=b\ne e$, there is $t^*>t_0$ with $\qt(t^*)\ne e$. Let $t_1$ be the last zero of $\qt$ in $[t_0,t^*]$. By continuity, there is $t_2\in(t_1,t^*]$ such that
\[
 \qt((t_1,t_2])\subset\Omega_e\setminus\{e\}.
\]
For $t_1<t\le t_2$, the fundamental theorem of calculus, the Cauchy--Schwarz inequality, \eqref{eq:supporting} and (V4) give
\[
\begin{aligned}
 |U(\qt(t_2))-U(\qt(t))|
 &=\left|\int_t^{t_2}\bigl(\nabla U(\qt(s)),\qtdot(s)\bigr)\,ds\right|\\
 &\le\int_t^{t_2}|\nabla U(\qt(s))|\,|\qtdot(s)|\,ds\\
 &\le\int_t^{t_2}\left[\phi(|\qtdot(s)|)
       +\phi^*(|\nabla U(\qt(s))|)\right]ds\\
 &\le\int_t^{t_2}\left[\Phi(\qtdot(s))-V_0(s,\qt(s))\right]ds\\
 &\le\int_t^{t_2}\left[\Phi(\qtdot(s))-V(s,\qt(s))\right]ds
 \le I(\qt).
\end{aligned}
\]
Letting $t\downarrow t_1$ makes the left-hand side tend to $+\infty$ by (V4), whereas the right-hand side is finite. This is a contradiction.
\end{proof}

\begin{lemm}\label{lem:classical}
Under the hypotheses of Theorem~\ref{thm:main}, let $\qt$ be the minimizer given by Proposition~\ref{prop:minimizer}. Then $\qt\in C^1(\R,\R^N)$ and $\nabla\Phi(\qtdot)\in C^1(\R,\R^N)$. Equation \eqref{eq:system} holds for every $t\in\R$, and $\qtdot(\pm\infty)=0$. If $\Phi^*\in C^2(\R^N)$, then $\qt\in C^2(\R,\R^N)$.
\end{lemm}

\begin{proof}
Fix $\eta\in C_0^\infty(\R,\R^N)$ and a compact interval $J$ containing its support. By Lemma~\ref{lem:noncollision}, $\qt(J)$ is compact and does not contain $e$. Hence, for sufficiently small $|s|$, the path $\qt+s\eta$ has the same endpoints as $\qt$ and its graph over $J$ stays in a fixed compact subset of $\R\times(\R^N\setminus\{e\})$.

Convexity and \eqref{eq:delta2} give, for $|s|\le1$ and almost every $t\in J$,
\[
 \Phi(\qtdot(t)+s\dot\eta(t))
 \le\frac L2\Phi(\qtdot(t))+\frac12\Phi(2\dot\eta(t)).
\]
The right-hand side is integrable on $J$. Since $\qt+s\eta=\qt$ outside $J$, this shows that $\qt+s\eta\in E$ for every small $s$, and then $\qt+s\eta\in\Gamma(a,b)$ by \eqref{eq:zero-set}. For the difference quotients, convexity of the function $s\mapsto\Phi(\qtdot(t)+s\dot\eta(t))$ gives, for $0<|s|\le1$,
\[
 \frac{\bigl|\Phi(\qtdot+s\dot\eta)(t)-\Phi(\qtdot)(t)\bigr|}{|s|}
 \le\Phi(\qtdot-\dot\eta)(t)+\Phi(\qtdot+\dot\eta)(t).
\]
The right-hand side is integrable on $J$. The potential difference quotients are bounded on $J$ by the mean value theorem, because $\nabla_xV$ is bounded on a compact neighborhood of the graph of $\qt$ over $J$. Therefore differentiation under the action integral is justified, and minimality of $\qt$ yields
\begin{equation}\label{eq:variation}
 \int_\R\bigl[\bigl(\nabla\Phi(\qtdot),\dot\eta\bigr)
 -\bigl(\nabla_xV(t,\qt),\eta\bigr)\bigr]\,dt=0
 \qquad(\eta\in C_0^\infty(\R,\R^N)).
\end{equation}

Set $w=\nabla\Phi(\qtdot)$. By \eqref{eq:fenchel-bound},
\begin{equation}\label{eq:momentum-integral}
 \int_\R\Phi^*(w(t))\,dt\le L\int_\R\Phi(\qtdot(t))\,dt<\infty.
\end{equation}
Superlinearity of $\Phi^*$ implies $w\in L^1_{\mathrm{loc}}(\R,\R^N)$. Equation \eqref{eq:variation} says that the distributional derivative of $w$ is $-\nabla_xV(t,\qt(t))$, which is continuous. Thus $w\in C^1(\R,\R^N)$.

Since $\nabla\Phi^*$ is the continuous inverse of $\nabla\Phi$, we have $\qtdot=\nabla\Phi^*(w)$ almost everywhere. The right-hand side is continuous, so $\qt\in C^1(\R,\R^N)$ and $\qtdot(t)=\nabla\Phi^*(w(t))$ for every $t$. Consequently $w=\nabla\Phi(\qtdot)$ pointwise, and \eqref{eq:system} holds for every $t$.

Assume now that $\Phi^*\in C^2(\R^N)$. Since $w\in C^1$ and $\qtdot=\nabla\Phi^*(w)$, the chain rule gives
\[
 \ddot{\qt}(t)=D^2\Phi^*(w(t))\,\dot w(t)
 =-D^2\Phi^*(w(t))\,\nabla_xV(t,\qt(t)),\qquad t\in\R,
\]
and hence $\qt\in C^2(\R,\R^N)$.

It remains to prove the velocity limits. For large $t$, $\qt(t)\in B_{\rho_b}(b)$ and therefore $V(t,\cdot)=V_0(t,\cdot)$ near $\qt(t)$. Since $b$ is a global maximizer of $V_0(t,\cdot)$ and $V_0$ is $C^1$ in $x$, we have $\nabla_xV_0(t,b)=0$ for all $t$. The function $\nabla_xV_0$ is uniformly continuous on $[0,\tau]\times\overline B_{\rho_b}(b)$ and periodic in $t$; thus
\[
 \dot w(t)=-\nabla_xV_0(t,\qt(t))\longrightarrow0\quad(t\to+\infty).
\]
Fix $\varepsilon>0$. Since $\Phi^*$ is continuous, strictly convex and vanishes only at $0$,
\[
 \delta:=\min_{|z|=\varepsilon}\Phi^*(z)>0.
\]
Convexity along rays gives $\Phi^*(z)\ge\delta$ whenever $|z|\ge\varepsilon$. By \eqref{eq:momentum-integral}, for all sufficiently large $t$ there exists $s\in[t,t+1]$ with $\Phi^*(w(s))<\delta$, and hence $|w(s)|<\varepsilon$. Since $\sup_{[t,t+1]}|\dot w|\to0$, we obtain $|w(t)|<2\varepsilon$ for all large $t$. Letting $\varepsilon\downarrow0$ gives $w(t)\to0$. As $\qtdot=\nabla\Phi^*(w)$ and $\nabla\Phi^*(0)=0$, it follows that $\qtdot(t)\to0$. The argument at $-\infty$ uses $a$ and an interval $[t-1,t]$ and is identical.
\end{proof}

\begin{proof}[Proof of Theorem~\ref{thm:main}]
Let $a,b\in\M$ be distinct. Proposition~\ref{prop:minimizer} gives a minimizer $\qt\in\Gamma(a,b)$. By Lemma~\ref{lem:noncollision}, $\qt$ avoids $e$. Lemma~\ref{lem:classical} shows that $\qt$ solves \eqref{eq:system} classically, has the limits prescribed in \eqref{eq:endpoints}, and belongs to $C^2$ when $\Phi^*\in C^2$. This proves the theorem.
\end{proof}

\begin{proof}[Proof of Corollary~\ref{cor:reverse}]
The symmetry of $V_0$ and \eqref{eq:zero-set} imply $V(-t,x)=V(t,x)$. Put $r(t)=q(-t)$. By (G4), $\nabla\Phi$ is odd, so $\dot r(t)=-\dot q(-t)$ and
\[
 \nabla\Phi(\dot r(t))=-\nabla\Phi(\dot q(-t)).
\]
Therefore
\[
 \frac{d}{dt}\nabla\Phi(\dot r(t))
 =\left.\frac{d}{ds}\nabla\Phi(\dot q(s))\right|_{s=-t}
 =-\nabla_xV(-t,r(t))=-\nabla_xV(t,r(t)).
\]
Thus $r$ solves \eqref{eq:system}, with $r(-\infty)=b$, $r(+\infty)=a$ and $\dot r(\pm\infty)=0$.
\end{proof}

\section{A sharp example}\label{sec:example}

We say that $V$ satisfies the Euclidean condition at spatial infinity if there are $R>|e|$ and $U_\infty\in C^1(\R^N,\R)$ such that
\begin{equation}\label{eq:S}
 |U_\infty(x)|\to+\infty\quad(|x|\to\infty),
 \qquad |\nabla U_\infty(x)|^2\le -V(t,x)
 \quad(|x|\ge R,\ t\in\R),
\end{equation}
and that it satisfies the analogous Orlicz condition if the last inequality is replaced by
\begin{equation}\label{eq:Sphi}
 \phi^*(|\nabla U_\infty(x)|)\le -V(t,x)\quad(|x|\ge R,\ t\in\R).
\end{equation}
For quadratic kinetic energy these two conditions are equivalent, since $\phi^*(s)=s^2/2$ and one may rescale $U_\infty$.

\begin{exam}\label{ex:barrier}
Let $\Phi(v)=|v|^2/2$, $e=(1,0,\ldots,0)$, $\beta\ge2$ and $\alpha\in\R$. Choose a nonincreasing function $f\in C^\infty((0,\infty),[0,1])$ such that
\[
 f(r)=1\quad\text{for }0<r\le\frac12,\qquad f(r)=0\quad\text{for }r\ge1,
\]
and define
\[
 V_0(t,x)=-\frac{f(|x-e|)}{|x-e|^\beta}
 -(1+\cos^2t)(1-f(|x-e|))
 \sum_{i=1}^N\frac{\sin^2x_i}{(1+x_i^2)^{\alpha/2}}.
\]
This function is smooth on $\R\times(\R^N\setminus\{e\})$ and $\pi$-periodic in $t$. For $0<|x-e|\le1/2$,
\[
 V_0(t,x)=-|x-e|^{-\beta},
\]
uniformly in $t$, so \textup{(V1)} holds. Every point of $\pi\Z^N$ lies at distance at least one from $e$, and both terms in the definition of $V_0$ vanish on $\pi\Z^N$. If $x\notin\pi\Z^N$ lies in the domain, then either $f(|x-e|)>0$ and the first term is negative, or $f(|x-e|)=0$ and at least one of the numbers $\sin x_i$ is nonzero, so the second term is strictly negative. Consequently, \textup{(V3)} holds with
\[
 \M=\pi\Z^N.
\]
For this kinetic energy, $\Phi^*(y)=|y|^2/2$ and $\Phi(2x)=4\Phi(x)$, so the global $\Delta_2$ bounds hold with $L=4$ and the kinetic hypotheses of Theorem~\ref{thm:main} are satisfied. Since $\phi^*(s)=s^2/2$, the function $U(x)=\log|x-e|$ satisfies $|U(x)|\to+\infty$ as $x\to e$ and
\[
 \phi^*(|\nabla U(x)|)=\frac1{2|x-e|^2}
 \le |x-e|^{-\beta}=-V_0(t,x),
 \qquad 0<|x-e|\le\frac12.
\]
Thus \textup{(V4)} holds.

Let $\rho=1/16$ and choose $\chi\in C^\infty([0,\infty),[0,1])$ with $\chi=1$ on $[0,1]$ and $\chi=0$ on $[2,\infty)$. Put
\[
 \Psi(x)=1-\sum_{k\in\Z^N}\chi\!\left(\frac{|x-\pi k|}{\rho}\right),
 \qquad
 V(t,x)=V_0(t,x)-t^2\Psi(x).
\]
On every bounded subset of $\R^N$, only finitely many summands are nonzero. Each summand is constant near its center and smooth away from it, so $\Psi\in C^\infty(\R^N)$. Since $4\rho<\pi$, at most one summand is nonzero at any point, and $0\le\Psi\le1$. If $\xi\in\M$ and $|x-\xi|<\rho$, the summand centered at $\xi$ equals one and all others vanish, so $\Psi(x)=0$. If $2\rho\le|x-\xi|\le3\rho$, the summand centered at $\xi$ and all other summands vanish, so $\Psi(x)=1$. Finally,
\[
 \dist\bigl(\xi,\{e\}\cup(\M\setminus\{\xi\})\bigr)\ge1,
 \qquad \rho<\frac1{10}.
\]
Thus \textup{(V5)} holds, and Theorem~\ref{thm:main} applies for every $\beta\ge2$ and $\alpha\in\R$. The identity $\cos^2(-t)=\cos^2t$ also shows that $V_0$ satisfies the symmetry assumption of Corollary~\ref{cor:reverse}.

We now take $\alpha>2$ and prove that \eqref{eq:Sphi} cannot hold. Consider $t=0$ and $x(s)=(s,0,\ldots,0)$ with $s>2$. Along this ray,
\[
 -V(0,x(s))=\frac{2\sin^2s}{(1+s^2)^{\alpha/2}}.
\]
Suppose that \eqref{eq:Sphi} holds with $U_\infty$ and $R$. For $s>\max\{2,R\}$, put $u(s)=U_\infty(x(s))$. Since $\phi^*(|\nabla U_\infty|)=\frac12|\nabla U_\infty|^2$, we obtain
\[
 |u'(s)|\le|\nabla U_\infty(x(s))|
 \le\frac{2|\sin s|}{(1+s^2)^{\alpha/4}}
 \le2s^{-\alpha/2}.
\]
Because $\alpha/2>1$, integration from any fixed $s_0>\max\{2,R\}$ to $s$ gives
\[
 |u(s)|\le|u(s_0)|+\int_{s_0}^\infty 2r^{-\alpha/2}\,dr.
\]
Thus $U_\infty$ is bounded along the ray $x(s)$, contradicting $|U_\infty(x)|\to+\infty$ as $|x|\to\infty$. Hence \eqref{eq:Sphi} fails. Since \eqref{eq:S} implies the inequality in \eqref{eq:Sphi} after multiplication by $1/2$, condition \eqref{eq:S} fails as well.
\end{exam}

\section*{Declaration of interests}

The authors declare that they have no known competing financial interests or personal relationships that could have appeared to influence the work reported in this paper.

\end{document}